\documentclass{amsart}
\usepackage{graphicx} 

\usepackage{amssymb,amsmath,amsthm,latexsym,mathtools,dsfont}
\usepackage[T1]{fontenc}
\usepackage{babel}[polish]
\usepackage{accents}
\usepackage{mathrsfs}
\usepackage[mathscr]{euscript}
\usepackage{mathtools}
\usepackage{mdwlist}
\usepackage{graphicx}
\usepackage{hyperref}
\usepackage{todonotes}
\usepackage{enumerate}
\usepackage[shortlabels]{enumitem}
\usepackage{a4wide}
\usepackage[normalem]{ulem}
\usepackage{bbm}
\usepackage{tikz,graphicx}
\usetikzlibrary{decorations.pathmorphing}
\usepackage{easyReview}

\usepackage{physics}
\usepackage{color}
\definecolor{amber}{rgb}{1.0, 0.75, 0.0}

\newcommand{\IR}{\mathbb{R}}

\newcommand{\IN}{\mathbb{N}}

\newcommand{\IK}{\mathbb{K}}

\newcommand{\I}{\mathcal{I}}
\newcommand{\J}{\mathcal{J}}

\newcommand{\CR}{\mathcal{CR}}
\newcommand{\w}{\mathbbm}

\newtheorem{thm}{Theorem}[section]

\newtheorem{lem}[thm]{Lemma}

\newtheorem{prop}[thm]{Proposition}

\begin{document}

\title{On some possibly basis sequence within $C[0,1]$}

\author{Joanna Garbuli\'nska-W\c{e}grzyn}
\address[J.~Garbuli\'nska-W\c{e}grzyn]{Mathematics Department, Jan Kochanowski University in Kielce, Uniwersytecka 7, 25-406 Kielce, Poland}
\email{jgarbulinska@ujk.edu.pl}

\author{Jaros{\l}aw Swaczyna}
\address[J.~Swaczyna]{Institute of Mathematics, {\L}\'od\'z University of Technology, Aleje Politechniki 8, 93-590 {\L}\'od\'z, Poland}
\email{jaroslaw.swaczyna@p.lodz.pl}


\begin{abstract}
We study behavior of the summing procedure within the space of continuous functions $C[0,1]$ in the context of ideal bases and the Faber-Schauder system. We identify a family of functions for which a summing procedure produces an ideal basis and prove that it does not produce an $\I$-basis for the whole $C[0,1]$ for any ideal $\I$. 
\end{abstract}

\maketitle
\section{Introduction \& Definitions}

We denote $\IN=\{1,2,3,\ldots\}$ and $\omega=\{0,1,2,\ldots\}$.

Schauder bases yield a well-studied setting for organizing separable Banach Spaces. Since celebrated Enflo's result \cite{Enflo} stating there are separable Banach Spaces without Schauder bases it is desirable to consider weaker notions of basis which are enjoyed by a wider class of separable Banach Spaces yet still possess some nice properties. One of the notions arising in such a context is the notion of ideal (equivalently: filter) basis, which weakens the condition about convergence of partial sums. It was firstly considered in \cite{CGK, GanichevKadets} and more recently in \cite{Kochanek, KS, RKS, KwS, ARTT, KM}. A similar idea of employing ideal convergence to weaken a certain notion of bases was also used in \cite{KaS2}. Results concerning this notion obtained so far established some results about continuity of coordinate functionals, possible choice of required ideals, number of examples, and possible norms of related projections. In the present work we produce another example that enables a better insight into this notion within the space of continuous functions $C[0,1]$.  

The aim of this paper is to consider the behavior of the summing procedure in the context of ideal bases. By the summing procedure we mean a situation in which a sequence $(\w{e}_n)$ is a basis of some space, and we define $\w{a}_n=\sum_{k=0}^n \w{e}_k$. It is well-known that if $(\w{e}_n)$ is a canonical basis, then $(\w{a}_n)$ is a Schauder basis of $c_0$, yet it turns out that in $\ell_p$ it is only a so-called ideal basis. The case of $\ell_p$ was first considered in \cite{CGK}, where it was proved that $(\w{a}_n)$ is not a standard basis, yet an $\I$-basis for the density zero ideal in $\ell_2$, and then thoroughly studied in \cite{KwS}, where a so-called critical ideal in all $\ell_p$'s was identified. In the present note we consider the consequences of applying this idea to the standard Faber-Schauder basis of $C[0,1]$. 
\subsection{Standard Faber-Schauder system}\label{ss:Schauder-Faber}
    By the standard Faber-Schauder system within $C[0,1]$, we mean the basis described in \cite{Semadeni}. In order to recall it, let us denote $p_0=0,p_1=1$ and $p_n=\frac{2i-1}{2^{k+1}}$ whenever $n=2^k+i$ for some $k\in\omega$ and $i\in\{1,\ldots,2^k\}$. Note that $\{p_n\colon n \in \omega\}$ is a set of all dyadic numbers within $[0,1]$. Next, we define 
    \begin{itemize}
        \item $\w{e}_0(t)=1-t$;
        \item $\w{e}_1(t)=t$;
        \item for $n\geq 2$ (as before, $n=2^k+i$), $\w{e}_n(p_n)=1$, $\w{e}_n(t)=0 $ for $t\in[0,1]\setminus(p_n-\frac1{2^{k+1}},p_n+\frac1{2^{k+1}})$, and $\w{e}_n$ is linear in both $[p_n-\frac1{2^{k+1}},p_n]$ and $[p_n,p_n+\frac1{2^{k+1}}]$.
         \end{itemize}
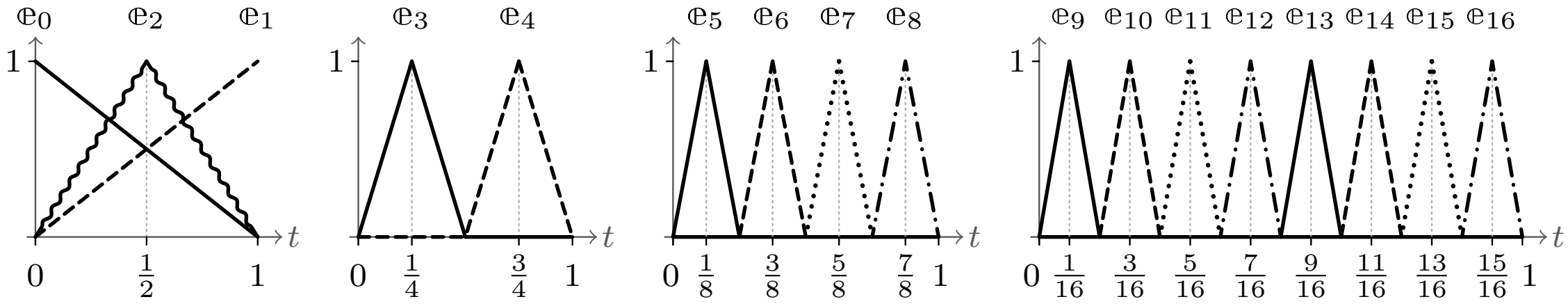
\begin{figure}[htbp]
\centering
\providecommand{\w}[1]{\mathbf{#1}}%
\resizebox{\linewidth}{!}{%
\begin{tikzpicture}[
    y=1.5cm,
    line join=round,
    line cap=round,
    os/.style={black!65,thin,->},
    wykres/.style={black,line width=.9pt},
    kreski/.style={
        wykres,
        dash pattern=on 2.7pt off 1.8pt
    },
    kropki/.style={
        wykres,line width=1.1pt,
        dash pattern=on .05pt off 2.51pt
    },
    kreskaKropka/.style={
        wykres,
        dash pattern=on 4.2pt off 2.2pt on .1pt off 2.2pt,
        dash phase=2.1pt
    },
    fala/.style={
        wykres,decorate,
        decoration={
            snake,
            amplitude=.5pt,
            segment length=4.1pt,
            pre length=2pt,
            post length=1pt
        }
    },
    rzut/.style={black!32,thin,densely dotted},
    liczba/.style={font=\footnotesize,inner sep=1pt},
    podpis/.style={above,inner sep=1pt,font=\small}
]

\def\osie#1{%
    \draw[os] ([xshift=-2pt]0,0) -- ([xshift=6pt]1,0)
        node[right,liczba] {$t$};
    \draw[os] (0,-.045) -- (0,1.14);
    \draw[thin] ([xshift=-1.6pt]0,1) -- (0,1);
    \node[liczba,left=2pt] at (0,1) {$1$};
    \foreach \x in {0,1}{
        \draw[thin] (\x,0) -- (\x,-.045);
    }
    \node[liczba,xshift=-#1] at (0,-.22) {$0$};
    \node[liczba,xshift=#1] at (1,-.22) {$1$};
}

\def\podzialka#1#2#3{%
    \draw[rzut] (#1,0) -- (#1,1);
    \draw[thin] (#1,0) -- (#1,-.045);
    \node[liczba] at (#1,-.22) {$\frac{#2}{#3}$};
}

\def\etykieta#1#2{%
    \node[podpis] at (#1,1.16) {$\w{e}_{#2}$};
}

\def\daszek#1#2#3#4{%
    \draw[#1] (#3,1) -- (#2,0);
    \draw[#1] (#3,1) -- (#4,0);
}

\begin{scope}[x=1.90cm]
    \osie{0pt}
    \podzialka{.5}{1}{2}

    \draw[wykres] (0,1) -- (1,0);
    \draw[kreski] (0,0) -- (1,1);
    \daszek{fala}{0}{.5}{1}

    \etykieta{0}{0}
    \etykieta{.5}{2}
    \etykieta{1}{1}
\end{scope}

\begin{scope}[xshift=2.76cm,x=1.83cm]
    \osie{0pt}
    \podzialka{.25}{1}{4}
    \podzialka{.75}{3}{4}

    \daszek{wykres}{0}{.25}{.5}
    \draw[wykres] (.5,0) -- (1,0);

    \daszek{kreski}{.5}{.75}{1}
    \draw[kreski] (0,0) -- (.5,0);

    \etykieta{.25}{3}
    \etykieta{.75}{4}
\end{scope}

\begin{scope}[xshift=5.45cm,x=2.27cm]
    \osie{.5pt}
    \draw[wykres] (0,0) -- (1,0);

    \foreach \x/\j/\n/\styl in {
        .125/1/5/wykres,
        .375/3/6/kreski,
        .625/5/7/kropki,
        .875/7/8/kreskaKropka}{
        \podzialka{\x}{\j}{8}
        \daszek{\styl}{\x-.125}{\x}{\x+.125}
        \etykieta{\x}{\n}
    }
\end{scope}

\begin{scope}[
    xshift=8.58cm,
    x=4.13cm,
    podpis/.append style={font=\footnotesize}
]
    \osie{1.8pt}
    \draw[wykres] (0,0) -- (1,0);

    \foreach \x/\j/\n/\styl in {
        .0625/1/9/wykres,
        .1875/3/10/kreski,
        .3125/5/11/kropki,
        .4375/7/12/kreskaKropka,
        .5625/9/13/wykres,
        .6875/11/14/kreski,
        .8125/13/15/kropki,
        .9375/15/16/kreskaKropka}{
        \podzialka{\x}{\j}{16}
        \daszek{\styl}{\x-.0625}{\x}{\x+.0625}
        \etykieta{\x}{\n}
    }
\end{scope}

\end{tikzpicture}%
}
\end{figure}
   
\newpage
\subsection{Ideal convergence}
We will be concerned with ideals $\I$ on the set of natural numbers $\omega$. By an ideal on a countable set $\omega$ we mean a family $\I \subseteq \mathcal{P}(\omega)$ such that:
\begin{itemize}
    \item $\I$ contains all finite subsets of $\omega$;
    \item if $A,B \in \I$, then also $A\cup B \in \I$;
    \item if $A \in \I$ and $B \subseteq A$, then also $B \in \I$.
\end{itemize}
We will focus on non-trivial ideals, that is, ideals $\I$ such that $\I \neq \mathcal{P}(\omega)$.

We will refrain from presenting a number of examples of ideals, limiting ourselves to just those needed in the sequel. In \cite{KwS} the following family of ideals was considered.

If $\w{t}=(t_n)\in\omega^\omega$ is increasing with $t_0=0$ and $\w{r}=(r_n)$ is a sequence of positive reals such that $\sum_{n\in\omega}r_n=\infty$, then we define the ideals:
\[\I_{\w{r}}=\left\{A\subseteq\omega: \sum_{n\in A} r_n<\infty\right\}.
\]
\[\I_{\w{r}}^\w{t}=\{A\subseteq\omega: \{k\in\omega: A\cap [t_k,t_{k+1})\neq\emptyset\}\in\I_{\w{r}}\}.
\]

In this paper by $\J$ we denote $\I_{\w{r}}^\w{t}$ for $t_0=0$, $t_{n+1}=2^{n}$ and  $r_n=\frac{1}{n+1}$. 

Following \cite{KSW}, for an ideal $\I$ on $\omega$ and a sequence $(x_n)$ of elements of some metric space $(X,d)$, we say that $(x_n)$ is $\I$-convergent to some $x\in X$ if almost all $x_n$'s, in the sense of $\I$, are arbitrarily close to $x$, that is, for every $\varepsilon>0$ we have $\{n \in \omega: d(x_n , x)> \varepsilon \} \in \I$. In such a case, we write $x_n \to_\I x$ or $\lim_{n,\I}x_n=x$. Note that for the particular ideal of asymptotic density zero, ideal convergence has been previously considered under the name of statistical convergence (see e.g. \cite{Fast, Fridy, Salat, Steinhaus}).

Similarly, for a Banach space $X$, we say that a series $(\w{x}_n)$ is $\I$-convergent to some $\w{x}\in X$, if the sequence $(\w{a}_n)$ of partial sums, given by $\w{a}_n = \sum_{i=0}^n \w{x}_i$, is $\I$-convergent to $\w{x}$. In such a case we write 
\[
\w{x}=\lim_{n,\I} \w{a}_n = \sum_{n,\I} \w{x}_n.
\]
Note that it means "almost all partial sums are close to $\w{x}$" rather than "sums of almost all elements are close to $\w{x}$". In fact, even though the second statement might be more intuitive at first thought, it does not make sense at all. 

Moreover, by $ \sum_{n\geq k,\I} \w{x}_n$ we mean $ \sum_{n,\I} \chi_{\{k,k+1,\ldots\}}(n)\w{x}_n.$
    
\subsection{Ideal Schauder bases}
Given a normed space $X$ over the real or complex field $\IK$, by a Schauder basis of $X$ we usually mean a sequence $(\w{u}_n)\subseteq X$ such that for any $\w{x}\in X$ there exists exactly one sequence of scalars $(\alpha_n)\subseteq \IK$ such that $\w{x}= \sum_{n=0}^{\infty} \alpha_n \w{u}_n$. In such a case we can associate with it a sequence of functionals $\w{u}_n^\star \colon X \to \IK $ such that $\w{u}_i^\star \colon \sum_{n=0}^{\infty} \alpha_n \w{u}_n \mapsto \alpha_i$. From Banach Space Theory, it is a standard yet nontrivial fact that whenever $X$ is a Banach space, all $\w{u}_n^\star$'s are continuous and linear (see e.g. \cite[Theorem 1.1.3]{AK}).

For an ideal $\I$ on $\omega$, we say that $(\w{e}_n)$ is an $\I$-basis of $X$, if for $\w{x}\in X$ there exists a unique sequence of scalars $(\alpha_n)$ such that  $\w{x}= \sum_{n,\I} \alpha_n \w{e}_n$. In such a case we also obtain linear mappings $\w{e}^\star_n$, yet their continuity is no longer clear, as discussed in \cite{RKS, KS, Kochanek}. Clearly, a standard Schauder basis is exactly an ideal Schauder basis for the ideal $Fin$ of finite subsets of $\omega$. 

Given any basis (standard or ideal) by $S_n(\w{x})$, or $S_n(\w{x}, (\w{e}_n))$, we denote $\sum_{k=0}^n \w{e}_k^\star(\w{x})\w{e}_k$. 

We will also need the notion of critical ideal, introduced in \cite{KwS}. We provide its definition in the generality appropriate for the context of our paper. Let $\hat{\w{e}}=(\w{e}_n,\w{e}_n^\star)_{n\in\omega}$. By $\CR(X,\hat{\w{e}})$ we mean 
\begin{itemize}
    \item the smallest ideal $\I$ such that $(\w{e}_n)$ is an $\I$-basis with a sequence of coordinate functionals $(\w{e}_n^\star)$;
    \item $P(\omega)$, if $\hat{\w{e}}$ is not a pair of an ideal Schauder basis and its associated coordinate functionals for any ideal $\I$.
\end{itemize} 
It is straightforward to verify that $\CR(X,\hat{\w{e}})$ is the smallest ideal containing the following set:
\[
\left\{\left\{ n \in \omega \colon \left\|\sum_{k=0}^n\w{e}^\star_k(\w{x})\w{e}_k -\w{x}\right\|>\varepsilon\right\}\colon \w{x}\in X,\ \varepsilon>0\right\},
\]
provided that $\w{e}_n^\star$ are continuous and $\w{e}_n^\star(\w{e}_k)=\delta_{nk}$.

The issue of looking for different ideals for which a given sequence is an $\I$-basis was considered in \cite{ARTT, RKS, KwS}. 
\subsection{Takagi function} For $m\in\omega$  let $D_m=\{0,\frac1{2^m},\frac2{2^m}\dots,1\}$, and let $d(t,D)$ denote the distance from $t$ to the set $D$.
The classical Takagi function is constructed on $[0,1]$ in the following way:
\[
f(t)=\sum_{m=0}^\infty d(t, D_m).
\]
It is continuous by the Weierstrass M-test, yet not differentiable at any dyadic point. We need the family of functions of this sort. Let $(a_m)$ be such that $\sum \frac{|a_m|}{2^m}<\infty.$
Define $g_m\colon [0,1]\to \IR$ as
\[
g_m(t) =a_m d(t,D_m).
\]
Next, let $g\colon[0,1]\to \IR$ be given as $g=\sum_m g_m$. Note that the series is uniformly convergent; hence, $g$ is continuous (since $d(x,D_m)\leq \frac1{2^{m+1}}$). We call any $g$ obtained in such a way a Takagi-like function. 

\section{Preliminaries}
In this section we prepare the setting for formulating the main result.
\subsection{Standard Faber-Schauder system}
For the sake of completeness, we recall the argument that the Faber-Schauder system is a basis of $C[0,1]$, so fix $g\in C[0,1]$. Firstly, note that for every $n$ and $k>n$, $\w{e}_k(p_n)=0$. The uniqueness follows; since convergence in $C[0,1]$ implies pointwise convergence, it must be that $\w{e}^\star_0(g)=g(0)$, $\w{e}^\star_1(g)=g(1)$, $\w{e}^\star_2(g)=g(\frac12)-\frac12g(1)-\frac12g(0)$, etc. More generally, as explained in \cite[section 2.4.2]{Semadeni}, we find that 
\[
\w{e}^\star_{2^k+i} (g)= g\left(\frac{2i-1}{2^{k+1}}\right)-\frac12\left(g\left(\frac{i-1}{2^k}\right)+g\left(\frac{i}{2^k}\right)\right).
\]
This also shows that a sequence $S_n(g)$ is convergent in dyadic points. Convergence follows from the uniform continuity of $g$, since $S_n(g)$ is piecewise linear, with the ends of the intervals of linearity being dyadic. Indeed, fix $\varepsilon>0$, and let $\delta$ be given by the uniform continuity of $g$ for $\varepsilon/2$. Next find $n$ such that all gaps in the set $\{p_0, p_1, \ldots, p_{n-1}, p_n\}$ are smaller than $\delta$. Take $t\in [0,1]$ and consider $m\leq n$ such that $|t-p_m|$ is minimal; then $|t-p_m|<\delta$.
Then
\[
|g(t)-\left(S_n(g)\right)(t)|\leq |g(t)-g(p_m)|+|g(p_m)-\left(S_n(g)\right)(p_m)|+|\left(S_n(g)\right)(p_m)-\left(S_n(g)\right)(t)|\leq \frac\varepsilon{2}+0+\frac{\varepsilon}2=\varepsilon.
\]
To see the inequality $|\left(S_n(g)\right)(p_m)-\left(S_n(g)\right)(t)|\leq \frac{\varepsilon}{2}$ fix $l\leq n$ such that $t\in [p_m, p_l]$ or $t\in [p_l, p_m]$ and for every $j\leq n$ we have $p_j\notin (p_m, p_l)\cup(p_l, p_m)$. Then $\left(S_n(g)\right)(p_m)=g(p_m)$, $\left(S_n(g)\right)(p_l)=g(p_l)$, $|p_m-p_l|<\delta$ (hence $|g(p_m)-g(p_l)|\leq \varepsilon/2$) and $S_n(g)$ is linear on the closed interval between $p_m$ and $p_l$. The inequality follows. 

Due to the arbitrary choice of $t\in[0,1]$ we get that $\left\|g-\left(S_n(g)\right)\right\|\leq \varepsilon$.
\subsection{$\I$-convergence and $\I$-bases}\label{ss:Ibazy}
We need the following alternative description of ideal $\J$. 
\begin{prop}\label{prop: IdJ}
    \begin{align*}
\J=\left\{A\subset \omega \colon \exists_{\text{non-negative, summable } (b_k)}\exists_{\varepsilon>0} \{k\in\omega\colon A\cap[t_k,t_{k+1})\neq\emptyset\}=\{k\in\omega\colon (k+1)b_k>\varepsilon \}
\right\}=\\
=\left\{A\subset \omega \colon \exists_{\text{non-negative, summable } (b_k)} \{k\in\omega\colon A\cap[t_k,t_{k+1})\neq\emptyset\}=\{k\in\omega\colon (k+1)b_k>1 \}\right\}
\end{align*}
\end{prop}
\begin{proof}
To improve readability, we start by showing the crucial mechanism in an easier setting. Namely, we prove that 
\[
\I_1:=\left\{A\subset \IN\colon \sum_{n\in A} \frac1n<\infty\right\}=\left\{A\subset \IN \colon \exists_{\text{non-negative, summable } (b_k)} A=\{k\in\IN\colon kb_k>1 \}\right\}=:\I_2
\]
To see $\I_1\subset \I_2$, let $A\in \I_1$ and consider
  \[
  b_k=\begin{cases}
  2/k,&k\in A,\\
  0,&k\notin A.
  \end{cases}
  \]
  Then $\sum_k b_k<\infty$ and $A=\{k:kb_k>1\}$; therefore $A\in \I_2$.

For the inclusion $\I_2\subset \I_1$ observe that
\[A\in \I_2 \implies \exists_{\text{non-negative, summable } (b_k)}\forall_{k\in A} kb_k>1 \implies \exists_{(b_k)}\forall_{k\in A} b_k>\frac1k,
    \] hence 
    \[
    \sum_{k\in A} \frac1k\leq \sum_{k\in A}b_k \leq\sum_{k\in \IN} b_k<\infty
    \]
    and $A \in \I_1$.

To conclude the equality claimed within the proposition it is enough to denote by $\I$ the ideal defined in its thesis and observe that  
\[
A \in \J \Leftrightarrow \{k\in \IN\colon A \cap[t_k,t_{k+1}) \neq \emptyset\}\in \I_1
\]
and 
\[
A \in \I \Leftrightarrow \exists_{\text{non-negative, summable } (b_k)} \{k\in\IN\colon A\cap[t_k,t_{k+1})\neq\emptyset\}=\{k\in\IN\colon kb_k>1 \}
\]
\end{proof}

We provide proof of the following folklore lemma for the readers' convenience.
\begin{lem}
    Suppose that $\sum_{n,\I} \w{x}_n =\w{x}$ and $f$ is continuous and linear. Then $\sum_{n,\I} f(\w{x}_n)=f(\w{x})$.
\end{lem}
\begin{proof}
    Let $\varepsilon>0$ and let $\delta>0$ be such that $\|\w{x}-\w{y}\|<\delta\implies \|f(\w{x})-f(\w{y})\|<\varepsilon$. It is enough to observe that, since $\sum_{n,\I} \w{x}_n =\w{x}$,  
    \[
    \left\{n\in \IN \colon \left\|\sum_{k=0}^n \w{x}_k -\w{x}\right\|\geq \delta \right\} \in \I
    \]
    and 
    \[
    \left\|\sum_{k=0}^n \w{x}_k -\w{x}\right\|< \delta \implies \left\|\sum_{k=0}^n f\left(\w{x}_k\right) -f\left(\w{x}\right)\right\|=\left\|f\left(\sum_{k=0}^n \w{x}_k\right) -f\left(\w{x}\right)\right\|<\varepsilon.
    \]
\end{proof}
\begin{prop}\label{prop:uniqueFunctionals}
    Suppose that $(\w{e}_n)$ is an $\I_0$-basis of $X$ with continuous coordinate functionals for some ideal $\I_0 $, and $\w{a}_n=\sum_{k=0}^n \w{e}_k$. If $(\w{a}_n)$ is an $\I$-basis for some ideal $\I$, then $\w{a}_n^\star=\w{e}^\star_n-\w{e}^\star_{n+1}$.
\end{prop}
\begin{proof}
    Let $\w{x}\in X$. By our assumption $\w{x}=\sum_{n,\I}\w{a}^\star_n (\w{x})\w{a}_n$, hence for every $k \in \omega$
    \[
    \w{e}^\star_k(\w{x})=\w{e}^\star_k\left(\sum_{n,\I}\w{a}^\star_n (\w{x})\w{a}_n\right)=\sum_{n,\I}\w{a}^\star_n (\w{x})\w{e}^\star_k(\w{a}_n)=\sum_{n\geq k,\I}\w{a}^\star_n (\w{x}),
    \]
    hence
    \[
    \w{a}_k^\star(\w{x})=\sum_{n\geq k,\I}\w{a}^\star_n (\w{x})-\sum_{n\geq k+1,\I}\w{a}^\star_n (\w{x})=\w{e}^\star_k(\w{x})-\w{e}^\star_{k+1}(\w{x}).
    \]
    Note that we do not assume a priori that $\w{a}_n^\star$ is continuous. 
\end{proof}
While dealing with ideal bases one has to check if $S_n(\w{x}, (\w{a}_n))$ converges to $\w{x}$ which might be inconvenient. However, if we are dealing with a space equipped with the Schauder basis $(\w{e}_n)$, and vectors $\w{a}_n$'s were obtained from $(\w{e}_n)$, it might be useful to investigate if
\[
S_n(\w{x}, (\w{a}_n))-S_n(\w{x}, (\w{e}_n))\mbox{ converges to } 0.
\]
Indeed, if for some $\I$ we get $S_n(\w{x}, (\w{a}_n))-S_n(\w{x}, (\w{e}_n)) \xrightarrow{n,\I} 0$, it follows that $S_n(\w{x}, (\w{a}_n))\xrightarrow{n,\I} \w{x}$. 

We repeat calculations from \cite[Example 3.4]{KwS} for the reader's convenience. Note that if $(\w{e}_n),\ (\w{e}^\star_n),$ $(\w{a}_n),\ (\w{a}^\star_n)$ are as in the proposition above, then 
\[
S_n(\w{x}, (\w{a}_n))=\sum_{k=0}^n \left( (\w{e}_k^\star-\w{e}_{k+1}^\star) (\w{x})\sum_{i=0}^k \w{e}_i\right) = \left(\sum_{k=0}^n \w{e}_k^\star (\w{x}) \w{e}_k \right)- \left(\w{e}_{n+1}^\star(\w{x}) \sum_{k=0}^n \w{e}_k\right)=
\]
\[
=S_n(\w{x},(\w{e}_n))-\w{e}_{n+1}^\star(\w{x}) \sum_{k=0}^n \w{e}_k,
\]
for any $\w{x}\in X$. Thus,
\[
S_n(\w{x}, (\w{e}_n))-S_n(\w{x}, (\w{a}_n))=\w{e}_{n+1}^\star(\w{x}) \sum_{k=0}^n \w{e}_k=\w{e}_{n+1}^\star(\w{x})\w{a}_n.
\]

\section{Main result}
In this section we deal with the real space $C[0,1]$. We fix the following symbols:
\begin{itemize}
    \item $\w{e}_n$ stands for the $n$'th function in the Faber-Schauder system;
    \item $\w{e}^\star_n\colon C[0,1]\to \IR$, given by 
    \begin{align}
\w{e}^\star_{2^k+i} (g)= g\left(\frac{2i-1}{2^{k+1}}\right)-\frac12\left(g\left(\frac{i-1}{2^k}\right)+g\left(\frac{i}{2^k}\right)\right)
\label{(1)}
  \end{align}
    for $k\in \omega$ and $i \in \{1, \ldots, 2^k\}$ is the $n$'th Faber-Schauder coordinate functional;
    \item $\w{a}_n=\sum_{k=0}^n \w{e}_k$;
    \item $\w{a}_n^\star=\w{e}^\star_n-\w{e}^\star_{n+1}$;
    \item $\hat{\w{a}}=(\w{a}_n, \w{a}_n^\star)_{n\in\omega}$.
\end{itemize}
We prove $3$ results.
\begin{thm}\label{thm:Lipsch}
    Let $X_1$ be the family of all Lipschitz functions in $C[0,1]$ equipped with the supremum norm. Then $(\w{a}_n)$ is a Schauder basis of $X_1$. 
\end{thm}
\begin{thm}\label{thm:Takagi}
    Let $X_2$ be the linear span of $X_1$ and the family of all Takagi-like functions. Then $\CR(X_2,\hat{\w{a}})=\J$. 
\end{thm}
\begin{thm}\label{thm:cont}
    The sequence $(\w{a}_n)$ is not an $\I$-basis of $X_3=C[0,1]$ for any ideal $\I$ on $\omega$. 
\end{thm}

Before we give the proofs, we formulate some technical lemma. 
\begin{lem}\label{l:szac}
    Whenever $n=2^k+i$ with $1\le i\le 2^k$,
  $ \left\|\w{a}_n\right\|=\left\|\sum_{j=0}^{2^k+i}\w{e}_j\right\|\in\left[\frac k2, k+2\right]\subset \left[\frac{\log_2n-1}{2},\log_2n+2\right].$
  
  In particular, $\|\w{a}_n\|\asymp\log n$ (for $n\ge4$ we have $\frac{\log_2n-1}{2}\ge\frac{\log_2n}{4}$).
\end{lem}
\begin{proof}
By the \emph{level $l$} we mean the functions $\w e_{2^l+1},\dots,\w e_{2^{l+1}}$.

The supports of these functions ($\w e_{2^l+1},\dots,\w e_{2^{l+1}}$) have pairwise disjoint interiors, so for every $t\in[0,1]$ and every level $l$ at most one of these functions is nonzero at $t$, and its value is at most $1$.
Therefore, since $\w e_0+\w e_1\equiv1$ and $2^k<n\le2^{k+1}$ (so $\w a_n$ involves only the levels $0,\dots,k$), $\sum_{j=0}^{2^k+i}\w{e}_j(t)\leq k +2$. For the lower bound take $t=\frac13$. On the interval $[\frac{s-1}{2^l},\frac{s}{2^l}]$, for $l\in \omega$ and $s\in \{1, \ldots, 2^l\}$, the only function of level $l$ that is nonzero is $\w e_{2^l+s}$. It is a tent of height $1$ with the peak at the midpoint $\frac{2s-1}{2^{l+1}}$ and half-width $2^{-(l+1)}$, while $d(x,D_l)=2^{-(l+1)}-|x-\frac{2s-1}{2^{l+1}}|$ there. Hence the sum of the functions of level $l$ equals $2^{l+1}d(x,D_l)$ at $x$. Since $d(x,D_l)=2^{-l}\operatorname{dist}(2^lx,\mathbb Z)$ and $2^l\equiv(-1)^l\pmod 3$, we get $d(\frac13,D_l)=\frac{2^{-l}}{3}$, so 
each level contributes $2^{l+1}d(\frac13,D_l)=\frac23$ at $t=\frac13$.
As $n\ge2^k$, the sum $\sum_{j=0}^n\w e_j$ contains all the levels $0,\dots,k-1$ and $\w e_0+\w e_1\equiv1$, while the remaining summands are nonnegative. Hence
\[
\|\w a_n\|\ \ge\ \sum_{j=0}^{n}\w e_j\big(\tfrac13\big)\ \ge\ 1+\frac{2k}{3}\ \ge\ \frac k2 .
\]
\end{proof}
Recall also that, by reasons described in section \ref{ss:Ibazy}, in each theorem we need to determine if $\w{e}_{n+1}^\star(g) \sum_{k=0}^n \w{e}_k$ converges to zero in the proper sense for all $g\in X_i$. 
We are ready to prove the first theorem.

\begin{proof}[Proof of Theorem~\ref{thm:Lipsch}]
    We stick to the representation $n=2^k+i$. By lemma \ref{l:szac} and definition of $\w{e}_n^\star$ we need to ask whether 
\[
k\left[g\left(\frac{2i-1}{2^{k+1}}\right)-\frac12\left(g\left(\frac{i-1}{2^k}\right)+g\left(\frac{i}{2^k}\right)\right)\right]\to 0
\]
with respect to $k$, and uniformly in $i\in\{1, \ldots, 2^k\}$ for all Lipschitz functions on $[0,1]$. Indeed, let $L=Lip(g)$. Then
\[
\left|k\left[g\left(\frac{2i-1}{2^{k+1}}\right)-\frac12\left(g\left(\frac{i-1}{2^k}\right)+g\left(\frac{i}{2^k}\right)\right)\right]\right|=\left|\frac{k}2\left[g\left(\frac{2i-1}{2^{k+1}}\right)-g\left(\frac{i-1}{2^k}\right)+g\left(\frac{2i-1}{2^{k+1}}\right)-g\left(\frac{i}{2^k}\right)\right]\right|\leq
\]
\[\leq\left|\frac{k}2\left[L\left(\frac{2i-1}{2^{k+1}}-\frac{i-1}{2^k}\right)+L\left(\frac{i}{2^k}-\frac{2i-1}{2^{k+1}}\right)\right]\right|=\left|\frac{kL}2\left[\frac1{2^{k+1}}+\frac{1}{2^{k+1}}\right]\right|= \frac{kL}{2^{k+1}}\to 0
\] 
\end{proof}
\begin{proof}[Proof of Theorem~\ref{thm:Takagi}]
    Since both families of Lipschitz and Takagi-like functions are clearly linear, each element of $X_2$ is a sum of a Lipschitz function and a Takagi-like function. Moreover, as we already established the representation of Lipschitz functions in the considered basis, it is enough to consider the Takagi-like part. So let $(a_m)$ be such that $\sum \frac{|a_m|}{2^m}<\infty$, $g_m\colon [0,1]\to \IR$, $g_m(t) =a_m d(t,D_m)$ and $g=\sum_m g_m$. Similarly to the previous proof, we investigate the behavior of 
    \[
k\left[g\left(\frac{2i-1}{2^{k+1}}\right)-\frac12\left(g\left(\frac{i-1}{2^k}\right)+g\left(\frac{i}{2^k}\right)\right)\right].
\]
 Pick $k\in \IN$ and $i\in \{1, \ldots,2^k\}$. Put $l^{(k)}_i=\frac{i-1}{2^k}$ and $l^{(k)}_{i+1}=\frac{i}{2^k}$ and note that $\left(l^{(k)}_i+l^{(k)}_{i+1}\right) /2=\frac{2i-1}{2^{k+1}}$. Note that the point $\left(l^{(k)}_i+l^{(k)}_{i+1}\right) /2=\frac{2i-1}{2^{k+1}}$ belongs to the set $D_{k+1}$, but does not belong to $D_m$ for any $m\leq k$. We now distinguish three cases:
\begin{enumerate}
\item[1)] if $m<k$, then $g_m\Big( \frac{l^{(k)}_i+l^{(k)}_{i+1}}{2}\Big)=\frac{g_m\big(l^{(k)}_i\big)+g_m\big(l^{(k)}_{i+1}\big)}{2}$ since $g_m$ is a linear function on the closed interval $\left[l^{(k)}_i,l^{(k)}_{i+1}\right]$,
\item[2)] if $m=k$, then $g_k\Big( \frac{l^{(k)}_i+l^{(k)}_{i+1}}{2}\Big)=\frac{a_k}{2^{k+1}}$ and $g_k\big(l^{(k)}_i\big)=g_k\big(l^{(k)}_{i+1}\big)=0$,
\item[3)] if $m>k$, then $g_m\Big( \frac{l^{(k)}_i+l^{(k)}_{i+1}}{2}\Big)=g_m\big(l^{(k)}_i\big)=g_m\big(l^{(k)}_{i+1}\big)=0$.
\end{enumerate}
Taking into account that $g=\sum_m g_m$ we have
\begin{align*}
 &g\left(\frac{2i-1}{2^{k+1}}\right)-\frac12\left(g\left(\frac{i-1}{2^k}\right)+g\left(\frac{i}{2^k}\right)\right)=\sum_m\left[g_m\left(\frac{2i-1}{2^{k+1}}\right)-\frac12\left(g_m\left(\frac{i-1}{2^k}\right)+g_m\left(\frac{i}{2^k}\right)\right)\right]=\\
 &=\sum_{m=0}^{k-1}\left[g_m\left(\frac{2i-1}{2^{k+1}}\right)-\frac12\left(g_m\left(\frac{i-1}{2^k}\right)+g_m\left(\frac{i}{2^k}\right)\right)\right]+\left[g_k\left(\frac{2i-1}{2^{k+1}}\right)-\frac12\left(g_k\left(\frac{i-1}{2^k}\right)+g_k\left(\frac{i}{2^k}\right)\right)\right]\\
&+\sum_{m=k+1}^{\infty} \left[g_m\left(\frac{2i-1}{2^{k+1}}\right)-\frac12\left(g_m\left(\frac{i-1}{2^k}\right)+g_m\left(\frac{i}{2^k}\right)\right)\right]=\frac{a_k}{2^{k+1}}.
\end{align*}
Applying the formula \eqref{(1)} we get
\[
\w{e}^\star_{2^k+i}(g) = \left[g\left(\frac{2i-1}{2^{k+1}}\right)-\frac12\left(g\left(\frac{i-1}{2^k}\right)+g\left(\frac{i}{2^k}\right)\right)\right]= \frac{a_k}{2^{k+1}}.
\]
By applying Lemma \ref{l:szac} we conclude that for any $n=2^k+i-1$ we get $\|\w{a}_n\|\in\left[\frac{k}4,k+2\right]$, hence
\[
\frac{(k+2)|a_k|}{2^{k+1}}\geq \left\|\w{e}_{n+1}^\star(g)\w{a}_n\right\|\geq \frac{k|a_k|}{2^{k+3}}.\]
Let $b_k=\frac{|a_k|}{8\cdot 2^k}$. Clearly $b_k$ is non-negative, and $\sum_k b_k <\infty \Leftrightarrow \sum_k \frac{|a_k|}{2^k}<\infty$, so we may conclude our claim by Proposition \ref{prop: IdJ} and the definition of Takagi-like function. Indeed, we have already shown that $\CR(X_2,\hat{\w{a}})\subset \J$, and for the other inclusion note that if $A \in \J$, then $A$ is defined by some $(b_k)$; thus it is enough to consider the Takagi-like function defined by $a_k=8\cdot 2^{k+1} b_{k+1}$ to obtain $A \in \CR(X_2,\hat{\w{a}})$.

\end{proof}
Theorem \ref{thm:cont} follows from the following Proposition.

\begin{prop}\label{prop:BadFunction}
There exists a function $g\in C[0,1]$ such that
$$
|\w{e}^\star_{2^k+i}(g)|=\frac{1}{k}
$$
for every $k\geq 1$ and $i\in\{1,\ldots,2^k\}$.
\end{prop}
\begin{proof}
For $n=2^{k}+i\in \IN$, with $k\geq 1$ and $i\in \{1,\dots, 2^k\}$ let $c_n=\frac{\sigma_{k, i}}{k}$, where $\sigma_{k, i}\in \{-1,1\}$ will be chosen below. Take $c_0=c_1=c_2=0$. For any $m\geq 1$ let 
\[
g_m=\sum_{j=1}^{2^m} c_{2^m+j}\w{e}_{2^m+j}=\frac{1}{m}\sum_{j=1}^{2^m} \sigma_{m, j}\w{e}_{2^m+j}.
\]

Then we define \[g=\sum_n c_{n}\w{e}_{n}=\sum_{m=1}^{\infty} g_m.
\]

We can choose the signs $\sigma_{m,i}$ in such a way that for every $k\geq 1$ we have $\Big\|\sum_{m=1}^k mg_m \Big\| \leq 1$.

Since $\|g_1\|=1$, the inequality holds for $k=1$, regardless of the choice of signs.

Suppose that $\Big\|\sum_{m=1}^k mg_m \Big\| \leq 1$ holds for some $k\geq 1$. Choose the signs $\sigma_{k+1,i}$ so that they are opposite to the signs of
$\sum_{m=1}^{k}mg_m
\left(\frac{2i-1}{2^{k+2}}\right),$
choosing either sign if this sum is zero.
Since $g_{k+1}$ vanishes on $D_{k+1}$, for every $x\in D_{k+1}$ we have
$\left|\sum_{m=1}^{k+1}mg_m(x)\right|
=\left|\sum_{m=1}^{k}mg_m(x)\right|
\leq 1.$
Moreover, by the choice of signs, for every $i\in\{1,\ldots,2^{k+1}\}$ we obtain
 \begin{align*}
&\left|\sum_{m=1}^{k+1}
mg_m\left(\frac{2i-1}{2^{k+2}}\right)\right|=\left|\left|\sum_{m=1}^{k}
mg_m\left(\frac{2i-1}{2^{k+2}}\right)\right|-1\right|\leq\max\left\{
\left\|\sum_{m=1}^{k}mg_m\right\|,1
\right\}\leq 1.
\end{align*}
Since $\sum_{m=1}^{k+1}mg_m$ is affine on every interval determined by two consecutive points of $D_{k+2}$, we conclude that
$\left\|\sum_{m=1}^{k+1}mg_m\right\|\leq 1. $ Thus, by induction, $\Big\|\sum_{m=1}^k mg_m\Big\|\leq 1$  holds for every $k\geq 1$. Since the sequence $\frac{1}{m}$ is decreasing and converges
to zero, by Dirichlet's test, the series
$$ \sum_{m=1}^{\infty}\frac1m(mg_m)
=\sum_{m=1}^{\infty}g_m$$
is uniformly convergent.
Furthermore, since $ \left\|\sum_{i=1}^{j} c_{2^m+i}\w{e}_{2^m+i}\right\| \leq\frac1m $
for every $j\in\{1,\ldots,2^m\}$, the series $\sum_n c_n \w{e}_n$ is uniformly convergent as well. Hence $g$ is continuous.

Next, fix $k\geq1$ and $i\in\{1,\ldots,2^k\}$. Put $l_i^{(k)}=\frac{i-1}{2^k}$, so $l_{i+1}^{(k)}=\frac{i}{2^k}$ and their midpoint is $\frac{2i-1}{2^{k+1}}$. We now distinguish three cases:
\begin{enumerate}
\item[1)] if $m<k$, then $g_m\Big( \frac{l^{(k)}_i+l^{(k)}_{i+1}}{2}\Big)=\frac{g_m\big(l^{(k)}_i\big)+g_m\big(l^{(k)}_{i+1}\big)}{2}$ since $g_m$ is a linear function on the closed interval $[l^{(k)}_i,l^{(k)}_{i+1}]$,
\item[2)] if $m=k$, then $g_k\Big( \frac{l^{(k)}_i+l^{(k)}_{i+1}}{2}\Big)=\frac{\sigma_{k,i}}{k}$ and $g_k\big(l^{(k)}_i\big)=g_k\big(l^{(k)}_{i+1}\big)=0$,
\item[3)] if $m>k$, then $g_m\Big( \frac{l^{(k)}_i+l^{(k)}_{i+1}}{2}\Big)=g_m\big(l^{(k)}_i\big)=g_m\big(l^{(k)}_{i+1}\big)=0$.
\end{enumerate}
Taking into account that $g=\sum_m g_m$ we have
\begin{align*}
 &g\left(\frac{2i-1}{2^{k+1}}\right)-\frac12\left(g\left(\frac{i-1}{2^k}\right)+g\left(\frac{i}{2^k}\right)\right)=\sum_m\left[g_m\left(\frac{2i-1}{2^{k+1}}\right)-\frac12\left(g_m\left(\frac{i-1}{2^k}\right)+g_m\left(\frac{i}{2^k}\right)\right)\right]=\\
 &=\sum_{m=1}^{k-1}\left[g_m\left(\frac{2i-1}{2^{k+1}}\right)-\frac12\left(g_m\left(\frac{i-1}{2^k}\right)+g_m\left(\frac{i}{2^k}\right)\right)\right]+\left[g_k\left(\frac{2i-1}{2^{k+1}}\right)-\frac12\left(g_k\left(\frac{i-1}{2^k}\right)+g_k\left(\frac{i}{2^k}\right)\right)\right]\\
&+\sum_{m=k+1}^{\infty} \left[g_m\left(\frac{2i-1}{2^{k+1}}\right)-\frac12\left(g_m\left(\frac{i-1}{2^k}\right)+g_m\left(\frac{i}{2^k}\right)\right)\right]=\frac{\sigma_{k,i}}{k}.
\end{align*}
Applying the formula \eqref{(1)} we get
\[
\w{e}^\star_{2^k+i}(g) = \left[g\left(\frac{2i-1}{2^{k+1}}\right)-\frac12\left(g\left(\frac{i-1}{2^k}\right)+g\left(\frac{i}{2^k}\right)\right)\right]= \frac{\sigma_{k,i}}{k}
\]
and $\left|\frac{\sigma_{k,i}}{k}\right|=\frac1k$.
\end{proof}

\begin{proof}[Proof of Theorem~\ref{thm:cont}]
As before, we need to take any $g\in C[0,1]$ and check if 
\[
\w{e}_{n+1}^\star(g) \w{a}_n
\]
tends to zero in some sense. But if we consider $g$ given by Proposition \ref{prop:BadFunction}, by applying lemma \ref{l:szac} and recalling that $n=2^k+i$ we get that for $n\geq 3$
\[
\left\|\w{e}_{n+1}^\star(g)\w{a}_n\right\|=|\w{e}^\star_{n+1}(g)|\,\|\w{a}_n\|\geq \frac{1}{k+1}\cdot \frac{k}{2}\geq \frac14.
\]
Thus $\sum_{j=0}^n\w{a}_j^\star(g)\w{a}_j-\sum_{j=0}^n\w{e}_j^\star(g)\w{e}_j\not\to_\I 0$, hence $\sum_{j=0}^n\w{a}_j^\star(g)\w{a}_j\not\to_\I g$, for any ideal $\I$ with $\omega\notin \I$.
\end{proof}

\section{Final remarks}
Our results might be seen in the context of \cite[Question 11.1]{KwS}. Let $X\in\{c_0, \ell_p\}$, $(\w{e}_n)$ be the canonical basis of $X$ and $(\w{a}_n)$ be a sequence such that for every $\w{x}\in X$ there exists a unique sequence of scalars $(\alpha_n)$ such that for every $k\in \omega$ we have 
\[
\w{e}^\star_k\left(\sum_{i=0}^n\alpha_i\w{a}_i\right)\to \w{e}^\star_k(\w{x}).
\]
The question asks if there exists an ideal $\I$ on $\omega$ such that $(\w{a}_n)$ is an $\I$-basis of $X$. Note that Proposition \ref{prop:uniqueFunctionals} explains that if $\w{a}_n=\sum_{j=0}^n\w{e}_j$ and $(\w{a}_n)$ is an $\I$-basis of $X$, it must be that $\alpha_n=\w{a}_n^\star(\w{x})=\w{e}_n^\star(\w{x})-\w{e}_{n+1}^\star(\w{x})$. Our results yield a negative answer for an analogous question asked for a sequence space obtained by representation of $C[0,1]$ via the Faber-Schauder system.

While considering the original question, it is worth mentioning that the summing procedure does not yield a direct negative answer. Indeed, it is a folklore fact that for $\w{a}_n=\sum_{i=0}^n \w{e}_i$ the sequence $(\w{a}_n)$ is a Schauder basis of $c_0$, and by \cite[Proposition 5.1]{KwS} it is an $\I_{1/n}$-basis of $\ell_p$ for every $p\in [1,\infty)$. However, if one iterates this procedure and defines $\w{u}_n=\sum_{i=0}^n\w{a}_i$, $\w{u}^\star_n=\w{a}^\star_n-\w{a}^\star_{n+1}$ (see Proposition \ref{prop:uniqueFunctionals} and the discussion after it), it is straightforward to verify that (we denote $S_n(\w{x},(\w{u}_n))=\sum_{j=0}^n\w{u}_j^\star(\w{x})\w{u}_j$) 
\[
\w{u}^\star_n=\w{e}^\star_n-2\w{e}^\star_{n+1}+\w{e}^\star_{n+2},
\]
\[
S_n(\w{x},(\w{u}_n))=S_n(\w{x},(\w{a}_n))-\w{a}_{n+1}^\star(\w{x})\w{u}_n= S_n(\w{x},(\w{e}_n))-\w{e}_{n+1}^\star(\w{x})\w{a}_n-(\w{e}_{n+1}^\star(\w{x})-\w{e}_{n+2}^\star(\w{x}))\w{u}_n.
\]
Thus for $n>k$
\[
\w{e}_k^\star(S_n(\w{x},(\w{u}_n)))=\w{e}^\star_k(\w{x})-\w{e}_{n+1}^\star(\w{x})-(\w{e}_{n+1}^\star(\w{x})-\w{e}_{n+2}^\star(\w{x}))(n+1-k)
\]
Note that $\w{e}_{n+1}^\star(\w{x})\to 0$ but for every $X\in \{c_0, \ell_p\}$ there exists $\w{x}\in X$ such that $(\w{e}_{n+1}^\star(\w{x})-\w{e}_{n+2}^\star(\w{x}))n\not\to 0$, hence $\w{u}_n$ will not yield a negative answer to \cite[Question 11.1]{KwS} (but we know by \cite[Example 3.4]{KwS} that it is not an $\I$-basis of $c_0$ for any $\I$).

For the sake of completeness we also show that $(\w{u}_n)$ is not an $\I$-basis in $\ell_p$ for any $p\geq 1$ and ideal $\I$ on $\omega$. We already know that 
\[
S_n(\w{x},(\w{e}_n))-S_n(\w{x},(\w{u}_n)) =\w{e}_{n+1}^\star(\w{x})\w{a}_n+(\w{e}_{n+1}^\star(\w{x})-\w{e}_{n+2}^\star(\w{x}))\w{u}_n
\]
for every $\w{x}\in \ell_p$. For $p>1$ let $\w{x}$ be given by 
\[
\w{e}_n^\star(\w{x})=\frac{(-1)^n}{(n+1)}.
\]
Then, using the power mean inequality, we obtain
\[
\|\w{u}_n\|=\left(1^p+2^p+\ldots+(n+1)^p\right)^{1/p}\geq\left(\frac{(1+2+\ldots+(n+1))^p}{(n+1)^{p-1}}\right)^{1/p}=\left(\frac{((n+1)(n+2)/2)^p}{(n+1)^{p-1}}\right)^{1/p}\asymp 
\]
\[
\asymp\left(\frac{n^{2p}}{n^{p-1}}\right)^{1/p}=\left(n^{1+p}\right)^{1/p}=n^{1+1/p},
\]
\[
\|\w{a}_n\|=(1^p+\ldots+1^p)^{1/p}=(n+1)^{{1/p}}.
\]
Thus
\[
\w{e}_{n+1}^\star(\w{x})\w{a}_n\to 0,
\]
but
\[
 \left\|(\w{e}_{n+1}^\star(\w{x})-\w{e}_{n+2}^\star(\w{x}))\w{u}_n \right\|= (|\w{e}_{n+1}^\star(\w{x})|+|\w{e}_{n+2}^\star(\w{x})|)\|\w{u}_n\| =\left(\frac{1}{n+2}+\frac{1}{n+3}\right)\|\w{u}_n\|\asymp \frac1n n^{1+1/p}=n^{1/p}\to\infty.
\]
 Similarly, even though for $p=1$ $\w{x}$ defined above is not an element of $\ell_p$, it is enough to consider $\w{x}$ given by 
\[
\w{e}_n^\star(\w{x})=\frac{(-1)^n}{(n+1)^{3/2}}.
\]
Then convergence $\w{e}_{n+1}^\star(\w{x})\w{a}_n\to 0$ still holds, but 
\[
 \left\|(\w{e}_{n+1}^\star(\w{x})-\w{e}_{n+2}^\star(\w{x}))\w{u}_n \right\|=\left(\frac{1}{(n+2)^{3/2}}+\frac{1}{(n+3)^{3/2}}\right)\|\w{u}_n\|\asymp \frac1{n^{3/2}} n^{2}=n^{1/2}\to\infty.
\]
In any case we obtain $S_n(\w{x}, (\w{u}_n))\not\to_\I \w{x}$ for every nontrivial $\I$, so we conclude our claim.

\section*{Acknowledgements}
We are grateful to Piotr Nowakowski, Michal Johanis, Tommaso Russo and Jan Kol{\'a}{\v{r}} for their useful comments given during Winter School in Abstract Analysis, section Analysis in January 2026. 
The second-named author acknowledges with thanks the funding received from the NCN project SONATA BIS 13 No. 2023/50/E/ST1/00067.

\section*{Declaration of generative AI and AI-assisted technologies in the manuscript preparation process}
This work was started in October 2025 and was initially supposed to evolve into a bigger project. However, due to recent speed-up of the AI-assisted mathematics, we decided to publish the current stage of our research. This paper was generated almost entirely without AI help. We used AI tools only to discuss the general behavior of continuous, non-differentiable functions, one inclusion in the proof of the folklore equality $\I_1=\I_2$, generating pictures in Section \ref{ss:Schauder-Faber} and the final check of errors and misspellings. The authors used ChatGPT (OpenAI). All AI-assisted outputs were reviewed and verified by the authors, who take full responsibility for the content of
the published article.

\bibliographystyle{plain}

\end{document}